\documentclass[11pt,reqno]{amsart}
\usepackage[T1]{fontenc}
\usepackage{lmodern,amssymb,microtype}
\usepackage[letterpaper,textwidth=6.05in,textheight=8.86in,centering]{geometry}
\usepackage{enumitem}
\usepackage{xcolor}
\usepackage{textcomp}
\newif\ifmarkchanges
\markchangestrue
\definecolor{proofedit}{HTML}{174F9D}
\definecolor{copyedit}{HTML}{902B50}

\DeclareRobustCommand{\mathfix}[1]{{\mathmark #1}}

\usepackage[hidelinks]{hyperref}
\hypersetup{pdftitle={The dimension conjecture and Jacobi's bounds as equivalent consequences of Janet's conjecture},
  pdfkeywords={Differential dimension, Jacobi bound, Kolchin polynomial, Janet conjecture}}
\setlist[enumerate]{label=\textup{(\roman*)},ref=\textup{(\roman*)},
                     leftmargin=2.45em,itemsep=3pt,topsep=5pt,parsep=0pt}
\newtheorem{mainthm}{Theorem}

\newtheorem{theorem}{Theorem}[section]
\newtheorem{lemma}[theorem]{Lemma}
\newtheorem{proposition}[theorem]{Proposition}
\newtheorem*{halltheorem}{Hall's theorem}
\newtheorem{corollary}[theorem]{Corollary}
\theoremstyle{remark}
\newtheorem{example}[theorem]{Example}
\newtheorem{remark}[theorem]{Remark}
\newtheorem*{unnumberedremark}{Remark}
\numberwithin{equation}{section}
\DeclareMathOperator{\trdeg}{trdeg}
\DeclareMathOperator{\dtrdeg}{dtrdeg}
\DeclareMathOperator{\Frac}{Frac}
\newcommand{\p}{\mathfrak p}
\newcommand{\D}{\mathsf D}
\newcommand{\SJ}{\mathsf{SJ}}
\newcommand{\WJ}{\mathsf{WJ}}
\newcommand{\Jan}{\mathsf{Jan}}
\newcommand{\Js}{J_{\mathrm{s}}}
\newcommand{\Jw}{J_{\mathrm{w}}}
\newcommand{\gen}[1]{\langle #1\rangle}
\newcommand{\jets}[2]{\nabla_{#1}#2}
\newcommand{\N}{\mathbb N}
\newcommand{\ord}{\operatorname{ord}}
\newcommand{\dd}{\dtrdeg_{\Delta}}
\newcommand{\roword}{\rho}
\title[From Janet's conjecture to dimension conjecture and Jacobi's bound]{From Janet\textquotesingle s conjecture to the differential dimension conjecture and
Jacobi\textquotesingle s bounds}
\author{Wei Li}
\address{State Key Laboratory of Mathematical Sciences, Academy of Mathematics and Systems Science, Chinese Academy of Sciences, Beijing, China}
\email{liwei@mmrc.iss.ac.cn}

\begin{document}
\begin{abstract}
For each fixed number $m\ge1$ of commuting derivations in
characteristic zero, we prove that the differential dimension
conjecture and both the strong and weak Jacobi's bounds are equivalent.
For $m\ge2$, Janet's conjecture for $m$ derivations implies all
three assertions for $k$ derivations whenever $1\le k\le m$.
 In fact, to establish the dimension conjecture and both Jacobi's
bounds for $1\le k\le m$, it suffices to exclude the constant
Kolchin polynomial $1$ for components of square systems of order
at most one with $m$ derivations. For square systems of dual Ritt
number at most $r$, the supremum of $a_{m-1}$ over components
with $a_m=0$ either equals $r$ or grows at least exponentially
in $r$.
\end{abstract}
\maketitle

\section{Introduction}

Several open problems in differential algebra concern bounds on
differential dimension and order for systems of differential equations.
The differential dimension conjecture predicts a lower bound depending
only on the numbers of equations and unknowns. The strong and weak
Jacobi bounds predict upper bounds on the generalized order in terms
of the order matrix of the system. We prove that these three conjectures
are equivalent for any fixed number of commuting derivations. In
Kolchin's formulation of the partial differential case~\cite[\S3]{kolchin},
they concern successive coefficients of the differential dimension polynomial.

Let $K$ be a differential field of characteristic zero with $m\ge1$
commuting derivations $\Delta=(\delta_1,\ldots,\delta_m)$. Let
$Y=(Y_1,\ldots,Y_n)$ be differential indeterminates over $K$ and
$F=(f_1,\ldots,f_s), \,1\le s\le n$,  a finite list of differential polynomials in
$K\{Y\}$. A \emph{component} of
$F=0$ is a minimal prime differential ideal $\p$ over the differential
ideal $[F]$ generated by $F$ in $K\{Y\}$.
Let $\eta$ be a generic zero of $\p$ over $K$. For
$t\in\N=\{0,1,\ldots\}$, let $\jets{t}{\eta}$ consist of the
coordinates of $\eta$ and their derivatives of total order at most
$t$. Put $H_\p(t)=\trdeg_K K(\jets{t}{\eta})$.
 By Kolchin's theorem~\cite[Chap.~II, \S12, Theorem~6]{kolchinbook},
there is a numerical polynomial $\omega_\p(t)$, called the
\emph{Kolchin polynomial} or \emph{differential dimension polynomial}
of $\p$, such that
\begin{equation}\label{kolchin}
 H_\p(t)=\omega_\p(t)=\sum_{i=0}^m a_i(\p)\binom{t+i}{i}
 \qquad(t\gg0).
\end{equation}
The coefficient $a_m(\p)$ of the Kolchin polynomial is the
\emph{differential dimension} of $\p$, that is, the differential
transcendence degree of $\eta$ over $K$. When $a_m(\p)=0$,
we call the nonnegative integer $a_{m-1}(\p)$ the
\emph{generalized order} of $\p$. For $m=1$ this is the usual order.

 The \emph{differential dimension conjecture}
($\D_m$) asserts that $a_m(\p)\ge n-s$. To state the bounds arising
from Jacobi's problem~\cite{jacobi}, let $e_{ij}$ be the highest
order of a derivative of $Y_j$ occurring in $f_i$, with
$e_{ij}=-\infty$ if $Y_j$ and all its derivatives are absent.
 We write $\ord F=\max(\{0\}\cup\{e_{ij}:1\le i\le s,\ 1\le j\le n\})$.
Following Cohn~\cite{cohn}, we define the \emph{strong} and
\emph{weak Jacobi numbers} of the order matrix $(e_{ij})$ by
\[
 \Js(F)=\max_{\sigma}\sum_{i=1}^s e_{i,\sigma(i)},\qquad
 \Jw(F)=\max_{\sigma}\sum_{i=1}^s\max\{0,e_{i,\sigma(i)}\},
\]
where $\sigma$ ranges over the injections from $\{1,\ldots,s\}$
to $\{1,\ldots,n\}$. A sum containing $-\infty$ is $-\infty$.
For a square system ($s=n$) and a component $\p$ with $a_m(\p)=0$,
the \emph{strong} and \emph{weak Jacobi's bounds} assert, respectively,
\[
 (\SJ_m)\quad a_{m-1}(\p)\le\Js(F),\qquad
 (\WJ_m)\quad a_{m-1}(\p)\le\Jw(F).
\]
Each conjecture ranges over all differential fields $K$ of characteristic zero
with the specified number of commuting derivations, all systems $F$
of the indicated sizes and all components $\p$ satisfying the
stated hypotheses.

 For ordinary differential systems, Ritt~\cite{ritt}
proved the dimension conjecture for linear systems and
for a single equation, and Gao, Li and Yuan~\cite{gly}
proved it for systems of generic differential polynomials.
Ritt~\cite{ritt1935} established Jacobi's bound for linear
systems and for systems in two unknowns, and
Lando~\cite{lando} proved the weak Jacobi's bound for first-order
systems. Further cases of Jacobi's bound were established
by Ollivier and Sadik~\cite{os} and Ollivier~\cite{ollivier2023}
for quasi-regular systems, by Li and Li~\cite{lili} for
characteristic sets of prime differential ideals under
arbitrary rankings, and by Dupuy and
Zureick-Brown~\cite[Theorem~1.2]{dzbred} for generically
reduced components of finite order.
In the partial differential case,
Li~\cite[Corollary~3.6]{li} proved the dimension conjecture
for systems of independent quasi-generic equations.
Tomasovic~\cite{tomasovic} established Jacobi's bound for
linear systems and for systems in at most two unknowns.
Kondratieva, Mikhalev and Pankratiev established
Jacobi's bound for systems independent at the prime
differential ideal in question, first in the ordinary
case~\cite{kmp1982} and subsequently in the partial
differential case~\cite{kmp}.
 
For both ordinary and partial differential equations,
Tomasovic~\cite[Theorem~6.1]{tomasovic} proved that
the dimension conjecture is equivalent to the assertion that the strong Jacobi number of every square system admitting a component of differential dimension zero is greater than \(-\infty\).
In the ordinary differential case, Cohn~\cite{cohn} proved that
$\WJ_1$ implies $\D_1$ by showing that a failure of $\D_1$ would
yield a counterexample to the weak Jacobi's bound with finite strong
Jacobi number. Ollivier~\cite{ollivier} outlined a simultaneous
approach to the two problems. Dupuy and Zureick-Brown~\cite[Theorem~1.3]{dzb}
state that the dimension conjecture implies Jacobi's bound over a
differentially closed field with one derivation.

 We prove that each of the two numerical Jacobi bounds is
equivalent to the dimension conjecture for any fixed number of
commuting derivations.

\begin{mainthm}\label{main}
For each $m\ge1$,
\[
             \D_m\quad\Longleftrightarrow\quad
             \SJ_m\quad\Longleftrightarrow\quad\WJ_m .
\]
\end{mainthm}

 For square systems, \emph{Janet's conjecture} $(\Jan_m)$, in the
nonlinear form proposed by Kolchin~\cite[p.~274]{kolchin}, asserts
that if $a_m(\p)=a_{m-1}(\p)=0$, then $\omega_\p=0$.
For $m=1$ this is automatic. Our next theorem shows that for $m\ge2$
even the exclusion of the constant Kolchin polynomial $1$ suffices
to imply the dimension conjecture.

\begin{mainthm}\label{janet}
For $m\ge2$ we have
\[
 \Jan_m\ \Longrightarrow\ \D_m\ \Longrightarrow\
 \D_{m-1}\ \Longrightarrow\ \cdots\ \Longrightarrow\ \D_1 .
\]
More precisely, if $\D_k$ fails for any $1\le k\le m$, there is a
square system of order at most one for $m$ derivations with a
component satisfying $\omega_\p(t)=1$ for every $t\ge0$.
\end{mainthm}

By Theorems~\ref{main} and~\ref{janet}, both ordinary Jacobi bounds
would follow if one could prove that, for every $n\ge1$ and every
system $F$ of $n$ differential equations of order at most one in
$n$ unknowns over a differential field of characteristic zero with
two commuting derivations, no component $\p$ of $F=0$ has Kolchin
polynomial $\omega_\p(t)\equiv1$.
Johnson~\cite{johnson} proved Janet's conjecture for linear systems.
Kondratieva's counterexamples~\cite{kond} concern the more general
problem of intersecting general components of differential hyperspaces.

\vskip3pt
How weak a uniform upper bound on $a_{m-1}$ would suffice to
imply the strong Jacobi bound? Our final theorem gives a
dichotomy between linear and at least exponential growth.
For a square system $F$,  Cohn~\cite{cohn} defined the
\emph{dual Ritt number} as the sum of the row maxima of the weak
order matrix,
\[
 \roword(F)=\sum_{i=1}^n\max\{0,e_{i1},\ldots,e_{in}\},
 \qquad \Js(F)\le\Jw(F)\le\roword(F).
\]
For $r\in\N$, let $\Phi_m(r)$ be the supremum of $a_{m-1}(\p)$
over all square systems $F$ with $\roword(F)\le r$ and all their
components $\p$ with $a_m(\p)=0$. The size of the system and the
coefficient field may vary, and the supremum may be infinite.

\begin{mainthm}\label{growth}
Fix $m\ge1$.
\begin{enumerate}
\item If $\D_m$ holds, then $\Phi_m(r)=r$ for every $r\in\N$.
\item If $\D_m$ fails, there exists $c>0$ such that
$\Phi_m(r)\ge\exp(cr)$ for all sufficiently large integers $r$.
\end{enumerate}
\end{mainthm}

Thus even a uniform subexponential bound on $a_{m-1}$ in terms
of $\roword(F)$ would imply both Jacobi bounds
(Corollary~\ref{growth-criterion}).

We outline the main ideas in the proofs of Theorems~\ref{main}--\ref{growth}.
Assume $\D_m$ and let $\p$ be a component with $a_m(\p)=n-s$.
Choose a tuple $V$ of derivatives of the unknowns whose images
modulo $\p$ are algebraically independent over $K$. By coupling
several copies of $F$ through one auxiliary unknown, we show that
in $K\{Y\}$ the entries of $V$ and all derivatives of the $f_i$
are jointly algebraically independent over $K$. Counting these
derivatives up to orders determined by an optimal assignment
of equations to unknowns gives $\SJ_m$. Conversely, if $\D_m$ fails,
localization yields a system $F=0$ of $s<n$ equations in $n$
unknowns with a component of differential dimension zero.
We adapt Cohn's substitution~\cite{cohn}
by replacing each $Y_j$ by $\delta_1^M Z_j$ and using one more
unknown to make the system square. The generalized order increases
by $nM$, while the weak Jacobi number is at most $s(\ord F+M)$.
Thus the resulting system violates $\WJ_m$ for $M$ large enough.
For Theorems~\ref{janet} and~\ref{growth}
we first arrange that the origin is a component. Adjoining a
transcendental constant gives the Kolchin polynomial $1$ in
Theorem~\ref{janet}. For Theorem~\ref{growth}, we start with a
system $P_1=0$ of $p$ equations in $2p$ unknowns and put
$h=\max\{1,\ord P_1\}$. Repeated composition gives $p$ equations
of order at most $\ell h$ in $2^\ell p$ unknowns. We then substitute
$Y_j=\delta_1 Z_j$ and make the system square using two auxiliary
unknowns. The resulting system $F_\ell=0$ satisfies
$\roword(F_\ell)\le p(\ell h+1)$ and has a component $\p_\ell$ with
$a_{m-1}(\p_\ell)=2^\ell p$.

The paper is organized as follows.
Section~\ref{compare} proves the comparison theorem, and
Section~\ref{sec:assignment} applies it to derive the
strong Jacobi's bound from the dimension conjecture.
Section~\ref{converse} completes the proof of Theorem~\ref{main}
by establishing that $\WJ_m$ implies $\D_m$. Section~\ref{sec:janet}
proves Theorem~\ref{janet}. Section~\ref{growth-section} proves
Theorem~\ref{growth}. 
 
\section{Algebraic independence under the dimension conjecture}\label{compare}

Let $K$ be a differential field with commuting derivations
$\Delta=(\delta_1,\ldots,\delta_m)$. For $\alpha\in\N^m$, the derivative operator
$\delta^\alpha=\delta_1^{\alpha_1}\cdots\delta_m^{\alpha_m}$
has order $|\alpha|=\alpha_1+\cdots+\alpha_m$.
Let $Y=(Y_1,\ldots,Y_n)$ be differential indeterminates over $K$. 
The differential polynomial ring in $Y$ over $K$ is
\(
 K\{Y\}=K[\delta^\alpha Y_j:\,\alpha\in \N^m, 1\leq j\leq n].
\)
For a finite tuple
$u=(u_1,\ldots,u_q)$ in a differential field extension of $K$,
the indexed family
\(
 \jets{t}{u}=(\delta^\alpha u_j:1\le j\le q,\ |\alpha|\le t)
\)
has $qB_m(t)$ entries, where $B_i(t)=\binom{t+i}{i}$.
We write $K\gen{u}$ for the differential field generated by $u$
over $K$  and $\dd$ for differential transcendence degree.
When several sets of derivations are involved, we indicate them
by subscripts, as in $K\{Y\}_\Delta$, $K\gen{u}_\Delta$.

Let $F=(f_1,\ldots,f_s)$ be a list of differential polynomials in
$K\{Y\}$, where $1\le s\le n$. The differential ideal generated
by $F$ is
\[
 [F]=(\delta^\alpha f_i:\alpha\in\N^m,\ 1\le i\le s)
 \quad\text{in }K\{Y\}.
\]
Let $X=(X_1,\ldots,X_n)$ be a tuple of differential
indeterminates over $K$ and put $G=K\gen{F(X)}$.

\begin{theorem}\label{comparison}
Assume $\D_m$. Let $\p$ be a component of $F=0$ with generic
zero $\eta$, and suppose that $a_m(\p)=n-s$.
If $V(Y)$ is a finite (possibly empty) tuple of
differential polynomials over $K$ and $V(\eta)$ is algebraically
independent over $K$, then the indexed family
\begin{equation}\label{joint}
 \bigl(\delta^\alpha f_i(X):1\le i\le s,\ \alpha\in\N^m\bigr),
 \qquad V(X)
\end{equation}
is algebraically independent over $K$. In particular the $f_i(X)$
are differentially independent over $K$, and for any finite tuple $U$ of
differential polynomials over $K$,
\begin{equation}\label{compareeq}
 \trdeg_K K(U(\eta))\ \le\ \trdeg_G G(U(X)).
\end{equation}
\end{theorem}

\begin{proof}
It suffices to prove algebraic independence of the family in
\eqref{joint} truncated to $|\alpha|\le R$, for every $R\ge0$.
Indeed, any polynomial relation involves only finitely many entries.
The empty tuple $V$ gives differential independence of the $f_i(X)$.
For \eqref{compareeq}, choose a subtuple $V$ of $U$ for which
$V(\eta)$ is a transcendence basis of $K(U(\eta))$ over $K$.
By \eqref{joint}, $V(X)$ is algebraically independent over $G$,
as is seen by clearing denominators. This proves the inequality.

Fix $R\in\N$ and let $a$ be the length of $V(Y)$. Put
\[
 N=B_m(R),\qquad h=sN+a,\qquad q=N+1.
\]
The tuple $\mathcal S_R=(\jets{R}{F(X)},V(X))$ has $h$ entries.
We construct $q$ specializations of $\mathcal S_R$ whose combined
transcendence degree over $K$ is at least $qh-N$.

Let $k$ be the algebraic closure of $K$ inside an algebraic closure
of $K\gen{\eta}$, and let $L=k\gen{\eta}$. The derivations extend
uniquely and commute in these algebraic extensions. Adjoin $qs$
differential indeterminates $\lambda_{\ell i}$ over $k$,
where $1\le\ell\le q$ and $1\le i\le s$, and put
$E=k\gen{\lambda}$. In $q$ blocks $Y^{(\ell)}$ of $n$ unknowns
each and one further unknown $u$, consider the equations over $E$
\begin{equation}\label{common}
 f_i(Y^{(\ell)})=\lambda_{\ell i}u
 \qquad(1\le\ell\le q,\ 1\le i\le s).
\end{equation}

We now construct a solution $(\eta^{(1)},\ldots,\eta^{(q)},0)$
of \eqref{common} such that each $\eta^{(\ell)}$ is a generic zero
of $\p$ over $K$ and the $qa$ entries of
$V(\eta^{(1)}),\ldots,V(\eta^{(q)})$ are jointly algebraically
independent over $E$.
Write $\p_k=\mathbb I_k(\eta)=\{g\in k\{Y\}:g(\eta)=0\}$ and
$B=k\{Y\}/\p_k$, so that $\Frac(B)=L$. For any differential field
extension $C$ of $k$ we have
\[
  C\{Y\}/\p_k C\{Y\}\ \simeq\ C\otimes_k B
       \ \hookrightarrow\ C\otimes_k L .
\]
The derivations act on tensor products by the product rule.
The injection follows by tensoring $B\hookrightarrow L$ with $C$. Since $k$ is algebraically closed,
$C\otimes_k L$ is a domain \cite[Corollary~1, p.~198]{zs}.
Thus $\p_k C\{Y\}$ is a prime differential ideal. Its contraction
to $K\{Y\}$ is $\p$, since $B\to C\otimes_k B$, $b\mapsto1\otimes b$,
is injective. Indeed, one can extend $1$ to a $k$-basis of $C$.

Set $C_0=E$. For $\ell=1,\ldots,q$, choose a generic zero
$\eta^{(\ell)}$ of $\p_k C_{\ell-1}\{Y\}$ over $C_{\ell-1}$ and put
$C_\ell=C_{\ell-1}\gen{\eta^{(\ell)}}$. By contraction, each
$\eta^{(\ell)}$ is generic for $\p$ over $K$, 
so $(\eta^{(1)},\ldots,\eta^{(q)},0)$ is a solution of \eqref{common}.

Since $k/K$ is algebraic, the entries of $V(\eta)$ remain
algebraically independent over $k$. By flatness of $C_{\ell-1}$
over $k$, the inclusion $k[V(\eta)]\hookrightarrow B$ induces
an injection
\[
 C_{\ell-1}[Z_1,\ldots,Z_a]\ \hookrightarrow\
 C_{\ell-1}\otimes_k B,\qquad Z_j\longmapsto 1\otimes V_j(\eta),
\]
where the $Z_j$ are indeterminates.  Under the isomorphism
$C_{\ell-1}\otimes_k B\simeq C_{\ell-1}\{\eta^{(\ell)}\}$ induced
by evaluation, $1\otimes V_j(\eta)$ maps to $V_j(\eta^{(\ell)})$.
Thus the entries of $V(\eta^{(\ell)})$ are algebraically independent
over $C_{\ell-1}$, which contains $E$ and all the preceding tuples
$V(\eta^{(i)})$ for $i<\ell$. Induction gives the required joint
algebraic independence over $E$.

Let $M$ be the vanishing ideal over $E$ of the point
$(\eta^{(1)},\ldots,\eta^{(q)},0)$. Choose a prime differential ideal
$Q\subseteq M$ minimal over the equations~\eqref{common}. Such a prime exists
by Zorn's lemma, since the intersection of a nonempty descending
chain of differential primes is a differential prime.
Write $(x^{(1)},\ldots,x^{(q)},v)$ for a generic zero of $Q$ and
$T=E\langle x^{(1)},\ldots,x^{(q)},v\rangle$. The entries of all
$V(x^{(\ell)})$ remain jointly algebraically independent over $E$,
since any relation modulo $Q$ would hold modulo $M$.

 Applying $\D_m$ to the component $Q$ of the system
\eqref{common}, with $qs$ equations in $qn+1$ unknowns, gives
\begin{equation}\label{dimstep}
                   \dd(T/E)\ge q(n-s)+1 .
\end{equation}
We claim that $v\ne0$. Otherwise for each $\ell$ contraction gives
\[
 [F(Y^{(\ell)})]\ \subseteq\ Q\cap K\{Y^{(\ell)}\}
 \ \subseteq\ M\cap K\{Y^{(\ell)}\}=\p^{(\ell)},
\]
where $\p^{(\ell)}$ is the copy of $\p$ in the $\ell$-th block.
Minimality gives $Q\cap K\{Y^{(\ell)}\}=\p^{(\ell)}$. Choose a
differential transcendence basis of each $K\gen{x^{(\ell)}}/K$.
Each basis has $n-s$ elements. Since $v=0$ under this assumption,
$T$ is differentially algebraic over the differential field generated
over $E$ by their union. Hence $\dd(T/E)\le q(n-s)$, contrary to
\eqref{dimstep}. Thus $v\ne0$.

Let $A$ be the ordinary field over $K$ generated by the $q$ lists
\[
       \bigl(\jets{R}{F(x^{(\ell)})},\,V(x^{(\ell)})\bigr)
       \qquad (1\le\ell\le q).
\]
Since $\lambda_{\ell i}=f_i(x^{(\ell)})/v$, the quotient rule shows
that $A(\jets{R}{v})$ contains all $qsN$ derivatives of the
$\lambda_{\ell i}$ through order $R$. They are algebraically
independent over $K$. The $qa$ entries of the $V(x^{(\ell)})$
are algebraically independent even over $E$, which contains
these parameter derivatives. Consequently
 \begin{equation} \label{eq-KA}
   \trdeg_K A+N\ \ge\ \trdeg_K A(\jets{R}{v})
          \ \ge\ qsN+qa=qh.
 \end{equation}

A nonzero polynomial relation over $K$ among the entries of
$\mathcal S_R$ would be an identity in $K\{X\}$. Evaluating it
at each $x^{(\ell)}$ would bound the transcendence degree of
each of the $q$ lists by $h-1$. Hence $\trdeg_K A\le q(h-1)$,
which together with \eqref{eq-KA} gives $q\le N$, contrary to
$q=N+1$.  Thus the entries of $\mathcal S_R$ are algebraically
independent over $K$ for every $R$.
\end{proof}

\begin{example}\label{excess}
 The hypothesis $a_m(\p)=n-s$ in Theorem~\ref{comparison}
is essential. For
$F=(Y_1,Y_1Y_2)$ the unique component is $[Y_1]$ and has
differential dimension one. Its second coordinate is transcendental
over $K$, whereas $X_2=(X_1X_2)/X_1$ belongs to $G$.
Thus \eqref{compareeq} fails even for a single coordinate.
\end{example}

\section{From the dimension conjecture to the strong Jacobi's bound}\label{sec:assignment}
 To deduce the strong Jacobi's bound from $\D_m$, we count
derivatives of each $f_i$ through order $t-r_i$ using only
derivatives of each $Y_j$ through order $t+c_j$. The choice of
the integers $r_i$ and $c_j$ rests on the following form of
Hall's theorem~\cite{hall}.

\begin{halltheorem}\hypertarget{hall-criterion}{}
Let \(n\ge1\), and for each \(i=1,\ldots,n\) let \(C_i\subseteq\{1,\ldots,n\}\)
be a finite set. There exists a permutation \(\sigma\in S_n\)
with \(\sigma(i)\in C_i\) for every \(i\) if and only if
\[
       \left|\bigcup_{i\in I} C_i\right|\ge |I|
       \qquad\text{for every }I\subseteq\{1,\ldots,n\}.
\]
\end{halltheorem}

\begin{lemma}\label{lem:cutoffs}
Let \(E=(e_{ij})\) be an \(n\times n\) matrix with \(n\ge1\) and
\(e_{ij}\in\mathbb Z\cup\{-\infty\}\). Suppose that for each
\(1\le h\le n\), the finite entries in any \(h\) rows occupy at
least \(h\) distinct columns.
Set \(J(E)=\max_{\tau\in S_n}\sum_{i=1}^n e_{i,\tau(i)}\).
Then \(J(E)\) is finite, and there exist integers \(r_1,\ldots,r_n\),
nonnegative integers \(c_1,\ldots,c_n\), and a permutation
\(\sigma\in S_n\) such that
\[
 \begin{aligned}
 e_{ij}&\le r_i+c_j &&(1\le i,j\le n),\\
 e_{i,\sigma(i)}&=r_i+c_{\sigma(i)} &&(1\le i\le n).
 \end{aligned}
\]
In particular, \(\sigma\) attains the maximum and
\[
 J(E)=\sum_{i=1}^n e_{i,\sigma(i)}
     =\sum_{i=1}^n r_i+\sum_{j=1}^n c_j .
\]
\end{lemma}
\begin{proof}
Put \(C_i=\{j:e_{ij}\ne-\infty\}\). By hypothesis,
\(\bigl|\bigcup_{i\in I}C_i\bigr|\ge |I|\) for every set \(I\) of rows.
By \hyperlink{hall-criterion}{Hall's theorem} there is a permutation
\(\tau\) with \(\tau(i)\in C_i\) for all \(i\). In particular,
\(J(E)\) is a finite integer.

Start with \(c_j^{(0)}=0\) for all \(j\). At step \(\ell\), subtract
the column cutoff \(c_j^{(\ell)}\) from each finite entry in column
\(j\) of the original matrix \(E\). In row \(i\), let \(r_i^{(\ell)}\) be the maximum of the
adjusted entries and \(C_i^{(\ell)}\) the set of columns attaining it. That is,
\[
 r_i^{(\ell)}=\max_{j\in C_i}\bigl(e_{ij}-c_j^{(\ell)}\bigr),
 \qquad C_i^{(\ell)}=\{j\in C_i:e_{ij}-c_j^{(\ell)}=r_i^{(\ell)}\}.
\]
Each \(C_i\) is nonempty, so \(r_i^{(\ell)}\) is a finite integer.
Since \(e_{ij}\le r_i^{(\ell)}+c_j^{(\ell)}\) for all \(i,j\), every
permutation \(\tau\in S_n\) satisfies
\[
 \sum_i e_{i,\tau(i)}
 \le \sum_i\bigl(r_i^{(\ell)}+c_{\tau(i)}^{(\ell)}\bigr)
 =\sum_i r_i^{(\ell)}+\sum_j c_j^{(\ell)}=:S_\ell .
\]
Thus \(J(E)\le S_\ell\) at every step. If some \(\sigma\in S_n\)
satisfies $\sigma(i)\in C_i^{(\ell)}$ for every $i$, then
\[
 S_\ell=\sum_i e_{i,\sigma(i)}\le J(E)\le S_\ell .
\]
We stop with this permutation.

If no such \(\sigma\) exists, \hyperlink{hall-criterion}{Hall's theorem}
applied to \(C_1^{(\ell)},\ldots,C_n^{(\ell)}\) gives a set \(I_\ell\)
of rows for which
\(
 J_\ell=\bigcup_{i\in I_\ell}C_i^{(\ell)},\, |J_\ell|<|I_\ell|.
\)
Increase the cutoff by one in each column of \(J_\ell\). Thus
\[
 c_j^{(\ell+1)}=
 \begin{cases}
 c_j^{(\ell)}+1,& j\in J_\ell,\\
 c_j^{(\ell)},& j\notin J_\ell .
 \end{cases}
\]
Let \(R_\ell=\{i:C_i^{(\ell)}\subseteq J_\ell\}\). By the definition
of \(J_\ell\), we have \(I_\ell\subseteq R_\ell\), possibly strictly.
For \(i\in R_\ell\), every adjusted entry attaining \(r_i^{(\ell)}\)
decreases by one. Every other finite adjusted entry was already at
most \(r_i^{(\ell)}-1\) by integrality. For \(i\notin R_\ell\), at
least one maximizing entry lies outside \(J_\ell\) and stays fixed.
Hence
\[
 r_i^{(\ell+1)}=
 \begin{cases}
 r_i^{(\ell)}-1,& i\in R_\ell,\\
 r_i^{(\ell)},& i\notin R_\ell .
 \end{cases}
\]
Summing the changes in the column cutoffs and the row maxima gives
\[
 S_{\ell+1}-S_\ell
 =|J_\ell|-|R_\ell|
 \le |J_\ell|-|I_\ell|\le-1 .
\]

After \(\ell\) updates, \(J(E)\le S_\ell\le S_0-\ell\). Thus there can be at
most \(S_0-J(E)\) updates. At the stopping step \(\ell\), take \(r_i=r_i^{(\ell)}\)
and \(c_j=c_j^{(\ell)}\). The column cutoffs \(c_j\) are nonnegative, and the
stopping permutation \(\sigma\) gives the required equalities.
\end{proof}

\begin{theorem}\label{assign}
For every $m\ge1$, the dimension conjecture $\D_m$ implies the
strong Jacobi's bound $\SJ_m$.
\end{theorem}

\begin{proof}
Assume \(\mathsf D_m\). 
Let $F=(f_1,\ldots,f_n)$ be a square system in
\(K\{Y_1,\ldots,Y_n\}_\Delta\) and
let $\p$ be a component of $F=0$ with $a_m(\p)=0$. 
Let $\eta$ be a generic zero of $\p$ over $K$.

 Let $X$ be a tuple of $n$ differential indeterminates
over $K$. Since $a_m(\p)=0$, Theorem~\ref{comparison} gives the
differential independence of $f_1(X),\ldots,f_n(X)$ over $K$.
To verify the hypothesis of Lemma~\ref{lem:cutoffs}, take any set \(I\)
of \(h\) rows of the order matrix \(E=(e_{ij})\) of \(F\). Put
\(C(I)=\{j:e_{ij}>-\infty\text{ for some }i\in I\}\).
The \(h\) elements \(f_i(X)\), \(i\in I\), all belong to
\(K\langle X_j:\,j\in C(I)\rangle_\Delta\), a field of differential
transcendence degree \mathfix{\(\lvert C(I)\rvert\)} over \(K\).
Thus \(|C(I)|\ge |I|=h\).
Since \(J(E)=\Js(F)\), Lemma~\ref{lem:cutoffs} gives integers
\(r_1,\ldots,r_n\) and \(c_1,\ldots,c_n\) such that
\begin{equation}\label{eq:dual}
 c_j\ge0,\qquad e_{ij}\le r_i+c_j,\qquad
       \sum_i r_i+\sum_j c_j=\Js(F).
\end{equation}

Take $t$ sufficiently large that $H_\p(t)=\omega_\p(t)$ and
$t\ge\max_i r_i$. Choose a subtuple $V(Y)$ of $\jets{t}{Y}$
such that $V(\eta)$ is a transcendence basis of
$K(\jets{t}{\eta})$ over $K$. Then $V$ has $H_\p(t)$ entries.
By Theorem~\ref{comparison}, the entries of
\[
 V(X),\qquad \jets{t-r_i}{f_i(X)}\quad(1\le i\le n)
\]
are jointly algebraically independent over $K$. All these entries
belong to the field
\[
 K\bigl(\delta^\beta X_j:1\le j\le n,\ |\beta|\le t+c_j\bigr).
\]
Indeed, $c_j\ge0$ for every $j$, and each derivative
$\delta^\alpha f_i(X)$ with $|\alpha|\le t-r_i$ involves
derivatives of $X_j$ of order at most
$e_{ij}+|\alpha|\le t+c_j$ whenever $X_j$ occurs. Counting gives
\begin{equation}\label{eq:weighted}
 \omega_\p(t)=H_\p(t)\le
 \sum_{j=1}^n B_m(t+c_j)-\sum_{i=1}^n B_m(t-r_i).
\end{equation}
The terms of degree $m$ on the right cancel. For fixed $u\in\mathbb Z$,
the coefficient of $t^{m-1}/(m-1)!$ in $B_m(t+u)-B_m(t)$ is $u$.
Since $a_m(\p)=0$, comparison of the coefficients of
$t^{m-1}/(m-1)!$ in~\eqref{eq:weighted} using~\eqref{kolchin} gives
\[
 a_{m-1}(\p)\le\sum_{j=1}^n c_j+\sum_{i=1}^n r_i=\Js(F).
\]
\end{proof}

\begin{corollary}\label{cor:finite-order}
Assume $\D_m$. Let $F=(f_1,\ldots,f_s)$ be a system of $s\le n$
differential polynomials in $n$ unknowns, and let $\p$ be a
component of $F=0$ with $a_m(\p)=n-s$. There exist integers
$r_1,\ldots,r_s$ and nonnegative integers $c_1,\ldots,c_n$ such that
\[
 e_{ij}\le r_i+c_j,\qquad
 \sum_{i=1}^s r_i+\sum_{j=1}^n c_j=\Js(F),
\]
and, for every $t\in\N$,
\begin{equation}\label{eq-unsquare}
 H_\p(t)\le \sum_{j=1}^n B_m(t+c_j) -
 \sum_{\substack{1\le i\le s\\ r_i\le t}} B_m(t-r_i).
\end{equation}
In particular, $a_{m-1}(\p)\le\Js(F)$.
\end{corollary}

\begin{proof}
Append $n-s$ rows of zeros to the order matrix to obtain a square
matrix $\widetilde E$. The original rows satisfy Hall's condition
by the proof of Theorem~\ref{assign}, and each added row meets
every column. Moreover, $J(\widetilde E)=\Js(F)$, since every
injection of the original rows into the columns extends to a
permutation and the added rows contribute zero.

Apply Lemma~\ref{lem:cutoffs} to $\widetilde E=(\widetilde e_{ij})$.
Since equality holds in column $\sigma(i)$ of each row, the
adjusted row maxima are
\(
 r_i=\max_j(\widetilde e_{ij}-c_j)
     =\widetilde e_{i,\sigma(i)}-c_{\sigma(i)}.
\)
Put $d=\min_j c_j$ and set
\(
 r_i'=r_i+d,\, c_j'=c_j-d
\) for $1\le i,j\le n$.
Then $c_j'\ge0$ and $r_i'+c_j'=r_i+c_j\ge\widetilde e_{ij}$
for all $i,j$. For each added row $i>s$, we have
$r_i=\max_j(-c_j)=-d$, so $r_i'=0$. The sum of the $n$ row
maxima increases by $nd$, while the sum of the $n$ column
cutoffs decreases by $nd$. Hence
\[
 \begin{aligned}
 \sum_{i=1}^s r_i'+\sum_{j=1}^n c_j'
 &=\sum_{i=1}^n r_i'+\sum_{j=1}^n c_j'\\
 &=\sum_{i=1}^n r_i+\sum_{j=1}^n c_j
 =J(\widetilde E)=\Js(F).
 \end{aligned}
\]

We now drop the primes and retain only the original $s$ rows.
For any $t\in\N$, repeat the count leading to~\eqref{eq:weighted}
with these normalized values. If $r_i>t$, no multi-index
$\alpha$ satisfies $|\alpha|\le t-r_i$. Thus only the indices
with $r_i\le t$ contribute to the second sum in~\eqref{eq-unsquare},
each contributing $B_m(t-r_i)$. For large $t$,
subtract $(n-s)B_m(t)$ from both sides and compare the coefficients
of $t^{m-1}/(m-1)!$ as in the proof of Theorem~\ref{assign}.
\end{proof}

\begin{example}\label{squares}
 The inequality~\eqref{eq:weighted} can be strict for all large $t$ even when
$a_{m-1}(\p)=\Js(F)$. Let $\Delta=\{D,\partial\}$ and set
\[
 F=(g_1^2,g_2^2),\qquad
 g_1=D^3Y_1+DY_2,\qquad g_2=D^2Y_1+2Y_2.
\]
The order matrix $\bigl(\begin{smallmatrix}3&1\\2&0\end{smallmatrix}\bigr)$
has $e_{ij}=r_i+c_j$ for $r=(1,0)$ and $c=(2,0)$, so $\Js(F)=3$.

Since $Dg_2-g_1=DY_2$, the quotient by
$\p=[g_1,g_2]=[D^2Y_1+2Y_2,DY_2]$ is the polynomial ring over $K$
in $\partial^jY_1,\partial^jDY_1,\partial^jY_2$ for $j\ge0$.
Thus $\p$ is prime. Every prime containing $g_i^2$ contains $g_i$,
so $\p$ is the unique component of $F=0$.

The relations $D^2Y_1=-2Y_2$ and $DY_2=0$ reduce the order.
Hence the three families contribute $t+1$, $t$ and $t+1$
independent derivatives through order $t\ge1$, respectively.
Substituting $r$ and $c$ into~\eqref{eq:weighted} gives
\[
 H_\p(t)=3t+2<3t+6=B_2(t+2)-B_2(t-1),
 \qquad a_1(\p)=3=\Js(F).
\]
With $D$ alone, the quotient is $K[Y_1,DY_1,Y_2]$ and
$H_\p(t)=3=B_1(t+2)-B_1(t-1)$ for $t\ge1$.
\end{example}

\section{From the weak Jacobi's bound to dimension conjecture}\label{converse}

 To complete the proof of Theorem~\ref{main}, it remains to
show that $\WJ_m$ implies $\D_m$. We argue by contraposition,
first reducing a failure of the dimension conjecture to the form
considered by Cohn. This reduction may require extending the
coefficient field.

\begin{lemma}\label{localize}
If $\D_m$ fails for a system of $s$ equations over $K$, then
there exist a differential field extension $K_0/K$ and a system
of $s$ equations in $n>s$ unknowns over $K_0$ with a component
of differential dimension zero.
\end{lemma}

\begin{proof}
Let \(F=(f_1,\ldots,f_s)\) be a system in \(n_0\) unknowns over \(K\)
with a component \(\p\) of differential dimension \(d<n_0-s\).
Choose a maximal differentially independent subtuple \(u\) of a
generic zero of \(\p\) over \(K\). Write the generic zero as \((u,v)\)
and the corresponding unknowns as \((U,V)\). Put
\(K_0=K\langle u\rangle_\Delta\).

By maximality of \(u\), each \(v_j\) satisfies a relation \(P_j(u,v_j)=0\)
with \(0\ne P_j\in K\{U,T\}_\Delta\). Since \(u\) is differentially
independent over \(K\), we have \(P_j(u,T)\ne0\).
Thus \(K\langle u,v\rangle_\Delta\) is differentially algebraic
over \(K_0\). In particular, \(u\) is a differential transcendence
basis and has \(d\) entries. Hence \(F(u,V)=0\) consists of \(s\)
equations in \(n=n_0-d>s\) unknowns over \(K_0\).

Put \(R=K\{U,V\}_\Delta\) and \(S=K\{U\}_\Delta\setminus\{0\}\).
The differential independence of \(u\) gives \(S\cap\p=\varnothing\)
and a differential isomorphism
\[
 S^{-1}R \xrightarrow{\ \sim\ } K_0\{V\}_\Delta,\qquad
 \frac{g(U,V)}{b(U)}\longmapsto\frac{g(u,V)}{b(u)}.
\]
Indeed, evaluation at \(u\) identifies the fraction field of
\(K\{U\}_\Delta\) with \(K_0\). Under this isomorphism,
\(S^{-1}[F]\) corresponds to \([F(u,V)]\), since both ideals are
generated by the images of all derivatives of the \(f_i\).
Moreover, \(S^{-1}\p\) corresponds to the ideal of all relations
of \(v\) over \(K_0\), since
\[
             \frac{g(u,v)}{b(u)}=0\quad\Longleftrightarrow\quad g\in\p .
\]

It remains to prove minimality. Let \(Q\) be a prime differential
ideal of \(S^{-1}R\) such that
\[
              S^{-1}[F]\subseteq Q\subseteq S^{-1}\p .
\]
Its contraction \(Q^c=\{g\in R:g/1\in Q\}\) is a prime differential
ideal. By the prime correspondence for localization
\cite[Prop.~3.11(iv)]{atiyah-macdonald},
\[
       [F]\subseteq Q^c\subseteq\p,\qquad Q=S^{-1}Q^c .
\]
Indeed, \(S\cap\p=\varnothing\) gives \((S^{-1}\p)^c=\p\), and
\(g/b\in Q\) if and only if \(g/1\in Q\) since \(b/1\) is a unit.
Minimality of \(\p\) now gives \(Q^c=\p\), hence \(Q=S^{-1}\p\).
Thus \(v\) is a generic zero of a component of \(F(u,V)=0\), whose
differential dimension is \(\dd(K_0\gen{v}/K_0)=0\).
\end{proof}

\begin{remark}
For one derivation, consider the equation \(V'=U\). Since it
determines all positive derivatives of \(V\), we have an isomorphism
of ordinary rings
\[
             K\{U,V\}/[V'-U]\simeq K\{U\}[V].
\]
At a generic zero \((u,v)\), the element \(u\) is differentially
transcendental over \(K\), and \(v\) is transcendental
over \(K_0=K\langle u\rangle\). Thus the component over \(K_0\)
has differential dimension zero and ordinary transcendence degree one.
\end{remark}

The comparison theorem yields a characterization of the dimension
conjecture involving a single coordinate.

\begin{corollary}\label{singleton}
For each $m\ge1$, $\D_m$ is equivalent to the following assertion.
For every square system $F(Y)=0$ over $K$ and every component
$\p$ with $a_m(\p)=0$, we have
\[
 Y_j\in K\gen{F(Y)}
 \quad\Longrightarrow\quad
 \p\cap K[Y_j]\ne(0)
 \qquad(1\le j\le n).
\]
\end{corollary}
\begin{proof}
One direction follows from~\eqref{compareeq}  with $U(Y)=Y_j$.
If $\D_m$ fails, take the system of Lemma~\ref{localize} with
$s$ equations in $N>s$ unknowns. Denote its coefficient field
by $K$ and its component of differential dimension zero by $P$.
For each $1\le i\le N-s$, adjoin two variables $U_i,V_i$
and three equations
\[
                   U_i=0,\qquad U_iV_i=0,\qquad \delta_1 V_i=0 .
\]
There are now $s+3(N-s)=N+2(N-s)$ equations and as many
unknowns. The differential ideal generated by $P$, all $U_i$ and
all $\delta_1V_i$ is prime, since its quotient is a polynomial ring
over $K\{Y\}/P$ in the jets $\delta^\alpha V_i$ with $\alpha_1=0$.
Any prime differential ideal contained in this ideal and containing
the enlarged system contracts to $P$ by minimality and contains
all $U_i$ and $\delta_1V_i$. Hence it equals that ideal.
The component still has differential dimension
zero, but each $V_i$ is transcendental over $K$ on it. At a tuple
of differential indeterminates, $V_i$ belongs to the differential
field generated by the enlarged list, since $V_i=(U_iV_i)/U_i$.
This contradicts the asserted criterion.
\end{proof}

For a system with \(s<n\), the substitution \(Y_j=\delta_1^M Z_j\)
increases \(a_{m-1}\) on a component of differential dimension zero
by \(nM\), whereas the order of each of the \(s\) equations increases
by at most \(M\). This difference is the basis of the proof of
Theorem~\ref{thm:weak-dimension}.

\begin{lemma}\label{shift}
Let \(\Delta=(\delta_1,\ldots,\delta_m)\), and let \(\p\) be a
component of a system \(F=0\) in \(A=K\{Y_1,\ldots,Y_n\}_\Delta\).
For an integer \(M\ge1\), define a differential \(K\)-homomorphism
\[
 \phi\colon A\longrightarrow B=K\{Z_1,\ldots,Z_n\}_\Delta,\qquad
 Y_j\longmapsto\delta_1^M Z_j .
\]
Put \(F_M=\phi(F)\). Then \(\p_M=\phi(\p)B\) is a component of
\(F_M=0\), and
\begin{equation}\label{eq:shift}
 \omega_{\p_M}(t)=\omega_\p(t-M)+n\bigl(B_m(t)-B_m(t-M)\bigr).
\end{equation}
For every integer $t\ge M$ one also has
\(
 H_{\p_M}(t)=H_\p(t-M)+n\bigl(B_m(t)-B_m(t-M)\bigr).
\)
 
In particular, if \(a_m(\p)=0\), then
\[
 a_m(\p_M)=0,\qquad a_{m-1}(\p_M)=a_{m-1}(\p)+nM .
\]
\end{lemma}
\begin{proof}
Write \(\mathbf e_1=(1,0,\ldots,0)\). The images
\(\phi(\delta^\beta Y_j)=\delta^{\beta+M\mathbf e_1}Z_j\)
are precisely the distinct jets \(\delta^\alpha Z_j\) with
\(\alpha_1\ge M\). Thus \(\phi\) is injective, and \(B\) is the
ordinary polynomial ring
\[
 B=\phi(A)[\mathcal U],\qquad
 \mathcal U=\{\delta^\alpha Z_j:\alpha_1<M,\ 1\le j\le n\}.
\]
Reducing coefficients by \(\phi(a)\mapsto a+\p\) gives
\[
 B/\p_M\simeq(A/\p)[\mathcal U],\qquad \phi^{-1}(\p_M)=\p .
\]
Indeed, a polynomial in \(\mathcal U\) belongs to \(\phi(\p)B\)
if and only if all its coefficients belong to \(\phi(\p)\).
Thus \(\p_M\) is prime, and it is differential by the product rule.

If \(Q\) is a prime differential ideal with
\([F_M]\subseteq Q\subseteq\p_M\), then
\[
             [F]\subseteq\phi^{-1}(Q)\subseteq\p .
\]
Minimality of \(\p\) gives \(\phi^{-1}(Q)=\p\), whence
\(\p_M=\phi(\p)B\subseteq Q\). This proves that \(\p_M\) is a
component of \(F_M=0\).

Let \(\zeta\) be the residue tuple of \(Z\) modulo \(\p_M\).
Since \(\phi^{-1}(\p_M)=\p\), the tuple \(\eta=\delta_1^M\zeta\)
is a generic zero of \(\p\). For \(t\ge M\), the jets
\(\delta^\alpha\zeta_j\) with \(|\alpha|\le t\) and \(\alpha_1\ge M\)
are precisely the jets of \(\eta\) through order \(t-M\).
The remaining jets are algebraically independent over
\(K\langle\eta\rangle_\Delta\) by the description of \(B/\p_M\)
above. For each \(j\) their number is
\[
 \#\{\alpha\in\mathbb N^m:|\alpha|\le t,\ \alpha_1<M\}
 =B_m(t)-B_m(t-M)=\sum_{\nu=0}^{M-1}B_{m-1}(t-\nu),
\]
where the sum groups the jets according to \(\alpha_1=\nu\).
Adding these counts to $H_\p(t-M)$ proves the jet formula.
Passing to eventual polynomials gives \eqref{eq:shift}.

If \(a_m(\p)=0\), then \(\deg\omega_\p\le m-1\), so translation
by \(-M\) preserves the coefficient of \(t^{m-1}\). Each of the
\(M\) summands \(B_{m-1}(t-\nu)\) has leading term
\(t^{m-1}/(m-1)!\). The asserted formulas for \(a_m(\p_M)\) and
\(a_{m-1}(\p_M)\) follow.
\end{proof}

\begin{unnumberedremark}
Let $\psi\colon A\to B$ be the differential $K$-homomorphism sending
$Y_1$ to $\delta_1^M Z_1$ and $Y_j$ to $Z_j$ for $j>1$.
As in Lemma~\ref{shift},
$\mathfrak q=\psi(\p)B$ is a component of $\psi(F)=0$, and
\[
 B/\mathfrak q\simeq (A/\p)[\delta^\alpha Z_1:\alpha_1<M].
\]
If $\zeta$ is a generic zero of $\mathfrak q$, then
$\eta=(\delta_1^M\zeta_1,\zeta_2,\ldots,\zeta_n)$ is a generic
zero of $\p$. For $t\ge M$, put
$L_t=K(\jets{t-M}{\eta_1},\jets{t}{\eta_2},\ldots,\jets{t}{\eta_n})$.
Counting the algebraically independent derivatives $\delta^\alpha\zeta_1$ with
$|\alpha|\le t$ and $\alpha_1<M$ gives
\[
 H_\p(t-M)\le \trdeg_K L_t
 =H_{\mathfrak q}(t)-\bigl(B_m(t)-B_m(t-M)\bigr)\le H_\p(t).
\]
If $a_m(\p)=0$, then $\omega_\p(t-M)$ and $\omega_\p(t)$ have
the same coefficient of $t^{m-1}$. Hence $a_m(\mathfrak q)=0$
and $a_{m-1}(\mathfrak q)=a_{m-1}(\p)+M$.
For $m=M=1$ this recovers Cohn's substitution~\cite[Appendix]{cohn}.
\end{unnumberedremark}

\begin{theorem}\label{thm:weak-dimension}
For every $m\ge1$, $\WJ_m$ implies $\D_m$. More precisely, if
$\D_m$ fails for a system over $K$, then over some differential
extension of $K$ there is a square system $G=0$ with a component
$\mathfrak q$ satisfying
\[
 a_m(\mathfrak q)=0,\qquad
 a_{m-1}(\mathfrak q)>\Js(G)=\Jw(G)\ge0 .
\]
\end{theorem}
\begin{proof}
Suppose that a system over $K$ violates $\D_m$.
By Lemma~\ref{localize}, over some differential extension $K_0/K$
there is a system $F=(f_1,\ldots,f_s)$ in $n>s$ unknowns with
a component $\p$ of differential dimension zero.
Let \(h\ge0\) bound the orders of the jets occurring in \(F\).
Choose an integer \(M>sh/(n-s)\), so that
\[
                         nM>s(h+M).
\]
By Lemma~\ref{shift}, the system \(F_M=(f_{1,M},\ldots,f_{s,M})\)
obtained by substituting \(Y_j=\delta_1^M Z_j\) has a component
\(\p_M\) with
\[
 a_m(\p_M)=0,\qquad a_{m-1}(\p_M)=a_{m-1}(\p)+nM\ge nM .
\]

Introduce one more unknown \(w\) and put \(L=Z_1+\cdots+Z_n\).
Consider the square system \(G=(g_1,\ldots,g_{n+1})\) given by
\[
 g_i=
 \begin{cases}
 f_{i,M}+w(L+i),&1\le i\le s,\\
 w(L+i),&s<i\le n+1 .
 \end{cases}
\]
Since \(s<n\), both \(g_n\) and \(g_{n+1}\) are given by the second
line. Thus
\[
 w=g_{n+1}-g_n\in[G],\qquad
 f_{i,M}=g_i-w(L+i)\in[G]\quad(1\le i\le s).
\]
Conversely, each \(g_i\) belongs to \([F_M,w]\). Hence
\([G]=[F_M,w]\), and evaluation at \(w=0\) induces a differential
isomorphism
\[
 K_0\{Z,w\}_\Delta/[G]\ \simeq\ K_0\{Z\}_\Delta/[F_M].
\]
The minimal differential primes correspond under this isomorphism.
Let \(\mathfrak q\) be the component of \(G=0\) corresponding to \(\p_M\).
All jets of \(w\) vanish modulo \(\mathfrak q\), and the isomorphism
preserves every jet of \(Z\). Thus \(\omega_{\mathfrak q}=\omega_{\p_M}\).

Each \(g_i\) contains every term \(wZ_j\), since \(w\) does not occur
in \(F_M\). All entries of the order matrix of \(G\) are therefore
finite, so the two Jacobi numbers coincide. Every entry in the first
\(s\) rows is at most \(h+M\), and every entry in the remaining rows
is zero. Consequently
\[
 0\le\Js(G)=\Jw(G)\le s(h+M)<nM\le a_{m-1}(\mathfrak q).
\]
Since \(a_m(\mathfrak q)=0\), this gives the required counterexample
to $\WJ_m$ over \(K_0\).
\end{proof}

\begin{proof}[Proof of Theorem~\ref{main}]
For each permutation, replacing the absent entries of the order
matrix by zero can only increase its sum. Thus $\Js(F)\le\Jw(F)$
and $\SJ_m\Rightarrow\WJ_m$. Theorems~\ref{assign}
and~\ref{thm:weak-dimension} complete the cycle
\[
 \D_m\ \Longrightarrow\ \SJ_m\ \Longrightarrow\ \WJ_m\
 \Longrightarrow\ \D_m .
\]
\end{proof}

\section{Janet's conjecture implies dimension conjecture}\label{sec:janet}

The proofs of Theorems~\ref{janet} and~\ref{growth} start with
the same reduction. From a counterexample to the dimension
conjecture we construct another in which the origin is a component.
For a tuple $Y=(Y_1,\ldots,Y_n)$ of differential indeterminates
over a differential field $E$, write $\mathfrak m_Y=[Y_1,\ldots,Y_n]$
for the vanishing ideal of the origin $(0,\ldots,0)$ in $E\{Y\}$. Thus the origin
is a component of $F(Y)=0$ precisely when $\mathfrak m_Y$ is a
minimal prime differential ideal over $[F]$.

\begin{lemma}\label{pin}
If $\D_k$ fails, there is a system of $p<N$ equations in $N$
unknowns over a differential field $E$ with $k$ commuting
derivations for which the origin is a component.
\end{lemma}
\begin{proof}
By Lemma~\ref{localize}, some system $F=0$ of $s<n$ equations
in $n$ unknowns over a differential field $K$ with derivations
$\Delta=(\delta_1,\ldots,\delta_k)$ has a component $\p$ of
differential dimension zero. Let $\eta$
be a generic zero of $\p$. Adjoin $2n$ differential indeterminates
$\lambda_{\ell j}$ to $K\gen{\eta}$ and put $E=K\gen{\eta,\lambda}$.
Consider the differential polynomial ring $E\{Y^{(1)},Y^{(2)}\}$
in two blocks of differential indeterminates
$Y^{(\ell)}=(Y_1^{(\ell)},\ldots,Y_n^{(\ell)})$, $\ell=1,2$.
Impose $F(Y^{(1)})=F(Y^{(2)})=0$ and the single equation
\begin{equation}\label{eq:point}
 \sum_{\ell=1}^2\sum_{j=1}^n
 \lambda_{\ell j}(Y_j^{(\ell)}-\eta_j)=0 .
\end{equation}
Let $M=\mathbb I_E((\eta,\eta))$ be the vanishing ideal of
$(\eta,\eta)$ in $E\{Y^{(1)},Y^{(2)}\}$. We claim that $M$ is minimal among
the prime differential ideals containing these $2s+1$ equations.

Let $Q\subseteq M$ be any prime differential ideal containing
these equations, and let $(x^{(1)},x^{(2)})$ be a generic zero of
$Q$ over $E$.
For $\ell=1,2$, the contraction of $M$ to $K\{Y^{(\ell)}\}$ is
the corresponding copy of $\p$. The contraction of $Q$ contains
$[F(Y^{(\ell)})]$ and hence equals that same prime by minimality.
Thus $C=K\gen{\eta,x^{(1)},x^{(2)}}$ is differentially algebraic
over $K$. By additivity of differential transcendence degree,
\[
 2n=\dd(E/K)\le\dd(C\gen{\lambda}/K)
    =\dd(C\gen{\lambda}/C)\le 2n .
\]
The $\lambda_{\ell j}$ are therefore differentially independent
over $C$, in particular linearly independent over $C$. Evaluating
\eqref{eq:point} at $(x^{(1)},x^{(2)})$ gives
$x^{(1)}=x^{(2)}=\eta$, so $Q=M$.

The invertible differential change of variables
$Y^{(\ell)}=Z^{(\ell)}+\eta$ carries this component to the origin.
There are $p=2s+1$ equations in $N=2n>p$ unknowns.
\end{proof}

\begin{lemma}\label{lift}
Suppose that the origin is a component of $F=0$ over a field $E$
with $k$ commuting derivations. For every $m\ge k$ there is an
extension $E'/E$ with $m$ commuting derivations extending the
original $k$ such that the origin remains a component of $F=0$.
\end{lemma}
\begin{proof}
Write $\Delta_j=(\delta_1,\ldots,\delta_j)$. Take $E'=E$ if
$m=k$. Otherwise let $E'=E(t_{k+1},\ldots,t_m)$, with the $t_j$
algebraically independent over $E$. For $1\le j\le k$, extend
$\delta_j$ to $E'$ by setting $\delta_j(t_\ell)=0$ for $k<\ell\le m$.
For $k<j\le m$, let $\delta_j=\partial/\partial t_j$ be the
$E$-linear partial derivative. These derivations commute, making
$E'$ a differential field with derivations $\Delta_m$.

Writing $Y=(Y_1,\ldots,Y_n)$, we identify $E\{Y\}_{\Delta_k}$
with the $\Delta_k$-differential subring
\[
 R=E[\delta_1^{\alpha_1}\cdots\delta_k^{\alpha_k}Y_j:
       \alpha\in\N^k,\ 1\le j\le n]\subseteq E'\{Y\}_{\Delta_m}.
\]
Let $Q$ be  any prime differential ideal of $E'\{Y\}_{\Delta_m}$
with $[F]_{\Delta_m}\subseteq Q\subseteq[Y]_{\Delta_m}$. Then
\(Q\cap R\) is a \(\Delta_k\)-prime ideal satisfying
\[
 [F]_{\Delta_k}\subseteq Q\cap R
 \subseteq [Y]_{\Delta_m}\cap R=[Y]_{\Delta_k}.
\]
By the minimality of $[Y]_{\Delta_k}$ over $[F]_{\Delta_k}$,
we have $Q\cap R=[Y]_{\Delta_k}$. Thus $Q$ contains every $Y_j$
and all its $\Delta_m$-derivatives, so $Q=[Y]_{\Delta_m}$.
\end{proof}

\begin{proof}[Proof of Theorem~\ref{janet}]
Suppose $\D_k$ fails, where $1\le k\le m$ and $m\ge2$.
Take $m-1$ copies of the system in Lemma~\ref{pin} in disjoint
blocks of unknowns. The origin remains a component, since a
differential prime contained in the origin ideal and containing all
the equations contracts to the origin ideal in each block.
Writing $p$ and $N$ for the total numbers of equations and unknowns,
we have $N-p\ge m-1$. By Lemma~\ref{lift} the origin remains a
component over a field $E'$ with $m$ derivations. Since $p<N$,
this disproves $\D_m$. Taking $(m,k)=(j,j-1)$ for each $j\ge2$
gives $\D_j\Rightarrow\D_{j-1}$ by contraposition.

Denote the $N$ unknowns by $Y_1,\ldots,Y_N$. Adjoin one unknown
$z$ and the $m$ equations $\delta_i z=0$ for $1\le i\le m$.
Since $p+m\le N+1$, we can make the system square by adding the
redundant equations $z^j\delta_1z=0$ for $1\le j\le N+1-p-m$.
The differential ideal
\[
 \p=[Y_1,\ldots,Y_N,\delta_1z,\ldots,\delta_mz]
\]
is prime with quotient $E'[z]$. Any differential prime contained
in $\p$ and containing the system contracts to the origin ideal in
$E'\{Y\}_{\Delta_m}$ and contains all the $\delta_i z$. Hence it
equals $\p$. A generic point of $\p$ is $(0,\ldots,0,\zeta)$,
where $\zeta$ is transcendental over $E'$ and
$\delta_i\zeta=0$ for $1\le i\le m$. Hence
\[
 H_\p(t)=\trdeg_{E'}E'(\zeta)=1\qquad(t\ge0).
\]
Thus $\omega_\p\equiv1$. Since $m\ge2$, it follows that
$a_m(\p)=a_{m-1}(\p)=0$, so $\p$ is a counterexample to $\Jan_m$.
Taking $k=m$ proves $\Jan_m\Rightarrow\D_m$ by contraposition.

It remains to show that the square system can be chosen to have
order at most one. We first describe a single reduction step.
Let $F(X)=0$ be any square system of order $h\ge2$ over $E'$
in $n$ unknowns $X=(X_1,\ldots,X_n)$. Introduce $mn$ new
unknowns $U_{ij}$ and the $mn$ defining equations
\[
 L_{ij}:=U_{ij}-\delta_i X_j=0
 \qquad(1\le i\le m,\ 1\le j\le n).
\]
In the $n$ equations of $F=0$, make the simultaneous substitutions
\[
 \delta^\alpha X_j\longmapsto\delta^{\alpha-\mathbf e_i}U_{ij},
 \qquad i=\min\{\ell:\alpha_\ell>0\},\quad |\alpha|\ge1,
\]
where $\mathbf e_i$ is the $i$th unit vector. Denote the resulting
list by $F^*$. Then $\widetilde F=(F^*,L)$ has $n+mn$ equations
in $n+mn$ unknowns and has order at most $\max\{h-1,1\}=h-1$.

For each substitution, commutativity of the derivations gives
\[
 \delta^{\alpha-\mathbf e_i}U_{ij}-\delta^\alpha X_j
 =\delta^{\alpha-\mathbf e_i}L_{ij}\in[L].
\]
Thus $F^*\equiv F\pmod{[L]}$ and $[\widetilde F]=[F,L]$.
Eliminating the $U_{ij}$ gives a differential isomorphism
\[
 E'\{X,U\}/[\widetilde F]\ \xrightarrow{\ \sim\ }\ E'\{X\}/[F],
 \qquad X_j\longmapsto X_j,\quad U_{ij}\longmapsto\delta_i X_j .
\]
This isomorphism induces a bijection between the components of
the two systems.

We now apply the reduction to the system constructed above, with
$X=(Y_1,\ldots,Y_N,z)$ and $n=N+1$. We repeat it as long as the
order exceeds one, replacing $X$ by $(X,U)$ and $n$ by $(m+1)n$
at each step. Since every derivation annihilates each coordinate
of $(0,\ldots,0,\zeta)$, the equations $U_{ij}=\delta_i X_j$
extend this generic point by zeros at each step. The order strictly
decreases, so we obtain a square system of order at most one with
a component $\mathfrak q$ whose generic point has $z$-coordinate
$\zeta$ as above and all other coordinates zero. Thus
\[
 \omega_{\mathfrak q}(t)=H_{\mathfrak q}(t)=\trdeg_{E'}E'(\zeta)=1\qquad(t\ge0).
\]
\end{proof}

\section{A growth dichotomy}\label{growth-section}

For one derivation, Cohn~\cite[Corollary~2]{cohn} proved that if
the dimension conjecture fails, the dual Ritt number need not
bound the order of a component of differential dimension zero.
Theorem~\ref{growth}\textup{(ii)} quantifies this failure for any
fixed number of derivations.

In the proof of Theorem~\ref{thm:weak-dimension}, we fixed a
system with fewer equations than unknowns and increased the order
of the substitution. Here we fix the substitution $Y_j=\delta_1 Z_j$
and increase the number of unknowns by repeatedly composing systems.
We start with the system of Lemma~\ref{pin}. The following lemma shows that
composition preserves the origin as a component.

\begin{lemma}\label{compose}
Suppose the origin is a component of $P(Y_1,\ldots,Y_n)=0$
over $E$. Let $X$ consist of disjoint blocks
$X^{(1)},\ldots,X^{(b)}$ of differential indeterminates over $E$.
For each $i$, let  $A_i\in E\{X^{(i)}\}^{r_i}$ be an ordered tuple
such that the origin is a component of $A_i=0$.
If $\sum_{i=1}^b r_i=n$, then the origin is a component of
$P(A_1,\ldots,A_b)=0$ in $E\{X\}$.
\end{lemma}
\begin{proof}
 Write $A=(A_1,\ldots,A_b)=(a_1,\ldots,a_n)$ and let
$\varphi\colon E\{Y\}\to E\{X\}$ be the differential $E$-homomorphism
sending $Y_j$ to $a_j$ for $1\le j\le n$. Since $A(0)=0$,
evaluation at the origin gives $\varphi^{-1}(\mathfrak m_X)=\mathfrak m_Y$.
For any prime differential ideal $Q$ with
$[P(A)]\subseteq Q\subseteq\mathfrak m_X$, we therefore have
\[
        [P]\subseteq\varphi^{-1}(Q)\subseteq\mathfrak m_Y.
\]
By minimality, $\varphi^{-1}(Q)=\mathfrak m_Y$. Thus every entry of
$A$ lies in $Q$, and for each $i$,
\[
 [A_i]\subseteq Q\cap E\{X^{(i)}\}\subseteq\mathfrak m_{X^{(i)}}.
\]
Minimality in the $i$th block gives equality on the right. Hence $Q$
contains every coordinate of $X$, so $Q=\mathfrak m_X$.
\end{proof}

\begin{proposition}\label{iterate}
 If $\D_m$ fails, there exist a differential field $E$ with $m$
commuting derivations and positive integers $p,h$ such that for
every $\ell\ge1$ there is a system $P_\ell=0$ of $p$ equations
in $N_\ell=2^\ell p$ unknowns over $E$ with $\ord P_\ell\le\ell h$
and with the origin as a component.
\end{proposition}
\begin{proof}
Let $A$ be a list of $p$ equations in $N>p$ unknowns as in
Lemma~\ref{pin}. We first construct a system of $p$ equations in
exactly $2p$ unknowns. Starting with $C_0=(X_1,\ldots,X_p)$, set
\[
 C_j=A\bigl(C_{j-1},X_{p+j},\underbrace{0,\ldots,0}_{N-p-1}\bigr)
 \qquad(1\le j\le p).
\]
The last $N-p$ entries define the origin in the single new
unknown $X_{p+j}$. Thus Lemma~\ref{compose} shows inductively
that the origin is a component of $C_j=0$ in $p+j$ unknowns.

Put $P_1=C_p$ and $h=\max\{1,\ord P_1\}$. For disjoint blocks
$X,X'$ of $N_\ell$ unknowns each, define
\begin{equation}\label{binary}
 P_{\ell+1}=P_1\bigl(P_\ell(X),P_\ell(X')\bigr).
\end{equation}
By Lemma~\ref{compose}, the origin remains a component.
 A derivative of order $d$ of an entry of $P_\ell$ has
order at most $\ord P_\ell+d$. Thus $\ord P_{\ell+1}\le h+\ord P_\ell$.
Since $N_1=2p$ and $N_{\ell+1}=2N_\ell$, induction gives
$N_\ell=2^\ell p$ and $\ord P_\ell\le\ell h$.
 
\end{proof}

We now apply a single differentiation to each unknown. Two auxiliary
variables allow us to make every unknown occur in every equation
while preserving the bound on the sum of the row orders.

\begin{proposition}\label{dense}
Suppose $\D_m$ fails, and  fix $E,p,h$ and $N_\ell$ as in
Proposition~\ref{iterate}. For each $\ell\ge1$ there is a square
system $F_\ell$ over $E$ satisfying
\begin{equation}\label{separation}
 \roword(F_\ell)\le p(\ell h+1),\qquad
 H_{\p_\ell}(t)=N_\ell B_{m-1}(t)\quad(t\ge0)
\end{equation}
on a component $\p_\ell$. Every unknown occurs in every equation.
The equations are irreducible and differentially independent over
the coefficient field, and $\p_\ell$ is generated as a differential
ideal by homogeneous linear polynomials.
\end{proposition}
\begin{proof}
Fix $\ell\ge1$, put $n=N_\ell$, and write
$P_\ell=(P_{\ell,1},\ldots,P_{\ell,p})$ as in
Proposition~\ref{iterate}. Let $v,w,Z_1,\ldots,Z_n$ be differential
indeterminates over $E$. Write $Z=(Z_1,\ldots,Z_n)$ and set
\[
 G_i=
 \begin{cases}
 P_{\ell,i}(\delta_1Z_1,\ldots,\delta_1Z_n), & 1\le i\le p,\\
 0, & p<i\le n.
 \end{cases}
\]
Since the origin is a component of $P_\ell=0$,
Lemma~\ref{shift} with $M=1$ shows that
$\mathfrak q=[\delta_1Z_1,\ldots,\delta_1Z_n]$ is a component
of $G_1=\cdots=G_n=0$.

Put $B=v+w\sum_{j=1}^n Z_j$ and define the square system
\begin{equation}\label{completion}
 F_\ell=\bigl(B,\ B+w,\ (B+w+wZ_i+G_i)_{i=1}^n\bigr).
\end{equation}
Each polynomial contains $v$ and every monomial $wZ_j$, since
the $G_i$ involve neither $v$ nor $w$. Each is irreducible,
being monic of degree one in $v$.

The first two equations and those indexed by $i>p$ have order
zero. Since $Y_j\mapsto\delta_1Z_j$ raises the order of each
derivative by one, we obtain
\[
 \roword(F_\ell)
 =\sum_{i=1}^p\ord(B+w+wZ_i+G_i)
 \le p(\ord P_\ell+1)\le p(\ell h+1).
\]

 The first two entries of $F_\ell$ recover $w$ by subtraction
and then $v=B-w\sum_j Z_j$. Thus $[F_\ell]=[v,w,G_1,\ldots,G_n]$.
The quotient map setting $v=w=0$ identifies the components
of $F_\ell=0$ with those of $G_1=\cdots=G_n=0$.
In particular, the inverse image of $\mathfrak q$ is the component
\(
 \p_\ell=[v,w,\delta_1Z_1,\ldots,\delta_1Z_n],
\)
which is generated by homogeneous linear differential polynomials.
 We have an isomorphism of $E$-algebras
\[
 E\{v,w,Z\}/\p_\ell
 \simeq E[\delta^\alpha Z_j:\alpha\in\N^m,\ \alpha_1=0,\ 1\le j\le n].
\]
Counting its indeterminates of order at most $t$ gives, for every $t\ge0$,
\[
 H_{\p_\ell}(t)
 =n\,\#\{\alpha\in\N^m:\alpha_1=0,\ |\alpha|\le t\}
 =n\binom{t+m-1}{m-1}=N_\ell B_{m-1}(t).
\]
This proves \eqref{separation}.

It remains to prove differential independence. Let
$U=(U_0,\ldots,U_{n+1})$ be the tuple obtained by setting
each $G_i$ equal to zero in \eqref{completion}. We can recover
the indeterminates from $U$ by the formulas
\[
 w=U_1-U_0,\qquad
 Z_i=\frac{U_{i+1}-U_1}{U_1-U_0}\quad(1\le i\le n),\qquad
 v=U_0-w\sum_{j=1}^n Z_j.
\]
Thus $E\gen{U}=E\gen{v,w,Z}$ has differential transcendence
degree $n+2$ over $E$, so the $n+2$ entries of $U$ are
differentially independent over $E$.

Suppose that $R(F_\ell)=0$ for a nonzero differential polynomial
$R$ over $E$. Let $R_d$ be its highest homogeneous part, of total
degree $d$ in the indeterminates and their derivatives.
Adjoin an indeterminate $s$ with $\delta_j s=0$ for all $j$.
Replacing $(v,w)$ by $(sv,sw)$ gives the polynomial identity
\[
 R\bigl(sU+(0,0,G_1,\ldots,G_n)\bigr)=0
 \qquad\text{in }E\{v,w,Z\}[s].
\]
Since $\delta^\alpha(sU_i)=s\delta^\alpha U_i$, the coefficient
of $s^d$ is $R_d(U)$. This is nonzero by the differential
independence of the entries of $U$, a contradiction.
\end{proof}

\begin{proof}[Proof of Theorem~\ref{growth}]
If $\D_m$ holds, Theorem~\ref{main} gives
$a_{m-1}(\p)\le\Js(F)\le\roword(F)$ for every square system
and every component of differential dimension zero. Hence
$\Phi_m(r)\le r$.

For the reverse inequality, the equation $\delta_1^rY=0$ has
dual Ritt number $r$ and defines
a prime differential ideal. The free jets are those with first
index less than $r$. Hence, for $t\ge r$, its jet function is
\[
       \sum_{\nu=0}^{r-1} B_{m-1}(t-\nu),
\]
so $a_m=0$ and $a_{m-1}=r$. This includes $r=0$, when the sum
is empty and the equation is $Y=0$. Thus $\Phi_m(r)=r$.

Suppose $\D_m$ fails. Fix $E,p,h$ as in Proposition~\ref{iterate}.
For each sufficiently large integer $r$, put
$\ell=\lfloor(r-p)/(ph)\rfloor$. By Proposition~\ref{dense}
and \eqref{separation},
\[
 \roword(F_\ell)\le p(\ell h+1)\le r,\qquad
 a_m(\p_\ell)=0,\qquad a_{m-1}(\p_\ell)=2^\ell p.
\]
Since $\ell\ge r/(2ph)$ for all sufficiently large $r$, we obtain
\[
 \Phi_m(r)\ge a_{m-1}(\p_\ell)\ge\exp(cr),
 \qquad c=\frac{\log 2}{2ph}.
\]
The same field $E$ works for every sufficiently large $r$, and
each pair $(F_\ell,\p_\ell)$ has the additional properties stated
in Proposition~\ref{dense}.
\end{proof}

\begin{corollary}\label{growth-criterion}
For fixed $m\ge1$, the three conjectures in Theorem~\ref{main}
hold if and only if there exists a function
$b\colon\N\to[0,\infty)$ with $\log(1+b(r))=o(r)$ such that
\[
 a_{m-1}(\p)\le b(\roword(F))
\]
for every square system $F$ and every component $\p$ with $a_m(\p)=0$. It suffices to require this bound when the equations
are irreducible and differentially independent, every unknown occurs
in every equation, and $\p$ is generated as a differential ideal by
homogeneous linear differential polynomials. In particular, a uniform
polynomial bound on this class suffices.
\end{corollary}
\begin{proof}
If $\D_m$ holds, take $b(r)=r$ by Theorem~\ref{growth}\textup{(i)}.
Conversely, assume the bound holds on the restricted class and
suppose that $\D_m$ fails. The proof of
Theorem~\ref{growth}\textup{(ii)} gives a constant $c>0$ and, for
each sufficiently large integer $r$, a system $F$ and a component
$\p$ in the stated class with $\roword(F)\le r$ and
$a_{m-1}(\p)\ge\exp(cr)$. Since $\log(1+b(j))=o(j)$, there is a
constant $C>0$ such that $b(j)\le C\exp(cj/2)$ for all $j\in\N$.
Consequently,
\[
 \exp(cr)\le a_{m-1}(\p)\le b(\roword(F))\le C\exp(cr/2),
\]
a contradiction for large $r$. Theorem~\ref{main} now gives both
Jacobi bounds.
\end{proof}

\section*{Acknowledgments}
The author developed and verified the mathematical arguments presented here. OpenAI's GPT models were used as auxiliary tools to explore possible approaches, discuss mathematical arguments, and assist in reviewing and proofreading the manuscript. The author takes full responsibility for the mathematical content and final form of the paper.

The author was partially supported by the Strategic Priority Research Program of the Chinese Academy of Sciences (grant XDA0480503), the National Key R\&D Program of China (grant 2023YFA1009401), and the National Natural Science Foundation of China (grants 12671568 and 12288201).

\end{document}